\documentclass{amsart}
\usepackage{graphicx}
\usepackage{amsmath}
\usepackage{amsthm}
\usepackage{amssymb}
\usepackage{tikz}
\usetikzlibrary{positioning}
\usepackage{hyperref}
\usepackage{float}

\newtheorem{thm}{Theorem}
\newtheorem{prop}[thm]{Proposition}

\newtheorem{cor}[thm]{Corollary}
\newtheorem{ques}{Question}

\newtheorem*{thm*}{Theorem}
\newtheorem*{lem*}{Lemma}

\theoremstyle{definition}
\newtheorem{defn}[thm]{Definition}
\newtheorem*{defn*}{Definition}
\newtheorem{rem}[thm]{Remark}

\def\PA{\mathsf{PA}}
\def\aca0{\mathsf{ACA}_0}
\def\rca0{\mathsf{RCA}_0}
\def\TA{\mathsf{TA}}

\def\lpa{{\mathcal L}_{\PA}}

\def\m3{{\mathbf M_3}}
\def\mn{{\mathbf M_n}}
\def\n5{{\mathbf N_5}}
\def\b2{{\mathbf B_2}}

\def\itt32{{\mathsf{ITT}}^3_2}

\def\Lato{\Lt_0(\mc{N} / \mc{M})}

\newcommand{\mc}[1]{\mathcal{#1}}

\DeclareMathOperator{\Eq}{Eq}

\DeclareMathOperator{\Cg}{Cg}
\DeclareMathOperator{\Lt}{Lt}
\DeclareMathOperator{\Ltr}{Ltr}

\DeclareMathOperator{\Def}{Def}

\DeclareMathOperator{\tp}{tp}

\theoremstyle{plain}
\newtheorem{introtheorem}{Theorem}

\theoremstyle{plain}
\newtheorem*{claim}{Claim}

\makeatletter
\@namedef{subjclassname@2020}{\textup{2020} Mathematics Subject Classification}
\makeatother

\begin{document}

\title[Lattice Problem Solution]{A characterization of the substructure lattices of countable models of $\PA$}
\author{Athar Abdul-Quader}
\date{December 26, 2026}
		


\begin{abstract}
The lattice problem for models of $\PA$ asks whether every finite lattice $L$ can be represented as the lattice of elementary substructures of a model of $\PA$. We solve this problem affirmatively. In fact, we prove that for every countable nonstandard $\mc{M}$ and every finite lattice $L$, there is $\mc{M} \prec_\text{cof} \mc{N}$ such that $\Lt(\mc{N} / \mc{M}) \cong L$. The proof combines the Gr\"{a}tzer-Schmidt theorem, a compactness argument, and the canonical partition theorem of Pr\"{o}mel and Voigt. We further characterize the substructure lattices of countable models of $\PA$ as precisely the subalgebra lattices of countable algebras.
\end{abstract}

\maketitle

\section{Introduction}

Given a model $\mc{M} \models \PA$, the collection of elementary substructures of $\mc{M}$, ordered by inclusion, forms a complete lattice. The meet of a collection of elementary substructures is their intersection, and their join is the Skolem closure of their union. We denote this lattice by $\Lt(\mc{M})$. Similarly, given $\mc{M} \preccurlyeq \mc{N}$, the collection $\{ \mc{K} : \mc{M} \preccurlyeq \mc{K} \preccurlyeq \mc{N} \}$ forms a complete lattice under inclusion, called the interstructure lattice $\Lt(\mc{N} / \mc{M})$. 

The lattice problem for models of $\PA$ is to determine which lattices can be represented as substructure or interstructure lattices of models of $\PA$. In this paper, we answer the following longstanding question affirmatively \cite[Chapter 12, Question 3]{ks}:

\begin{ques}\label{latticeq}
	Is every finite lattice isomorphic to some $\Lt(\mc{M})$?
\end{ques}

The systematic study of this problem originated with Gaifman's work on minimal types \cite{gaifman}. Gaifman showed that for every set $I$, every model $\mc{M}$ has an elementary end extension $\mc{N}$ such that $\Lt(\mc{N} / \mc{M}) \cong \mc{P}(I)$, the Boolean algebra of all subsets of $I$. Soon after, Schmerl \cite{schmerl78} proved that every finite distributive lattice can be represented as an interstructure lattice of an elementary end extension of a model of $\PA$. Early examples of nondistributive substructure lattices were obtained by Paris \cite{paris-m3} and Wilkie \cite{wilkie}. Despite considerable progress in the intervening years, the problem remained open. Indeed, even for the family of lattices $\mn$, consisting of a top element, a bottom element, and $n$ pairwise incomparable atoms, the case $n = 16$ remained open. We refer the interested reader to \cite{aaqkossak} and \cite[Chapter 4]{ks} for further background and historical details.

In their 2006 monograph, Kossak and Schmerl \cite[p. 133]{ks} entertained two possibilities. One was that $\mathbf{M}_{16}$ might never occur as an interstructure lattice. The other, which we establish here, was the following.

\begin{introtheorem}\label{mainthm}
Let $L$ be a finite lattice. Every countable nonstandard $\mc{M} \models \PA$ has a cofinal elementary extension $\mc{N}$ such that $\Lt(\mc{N} / \mc{M}) \cong L$.
\end{introtheorem}

Here, an elementary extension $\mc{N}$ of $\mc{M}$ is cofinal if for every $b \in N$ there is $a \in M$ such that $b < a$. Taking $\mc{M}$ to be a nonstandard prime model yields an affirmative answer to Question \ref{latticeq}. Therefore, for any completion $T$ of $\PA$ besides True Arithmetic $\TA$, every finite lattice is isomorphic to the substructure lattice of a model of $T$.

In \cite{schmerl-cpp}, Schmerl introduced a combinatorial technique for constructing elementary extensions with prescribed finite interstructure lattices. In \cite{schmerl-cong-93}, he used this technique, together with a canonical partition theorem of Pr\"omel and Voigt \cite{promel-voigt}, to establish Theorem A under the additional assumption that $L$ admits a finite congruence representation. Thus, a positive solution to the finite lattice representation problem in universal algebra would imply a positive solution to the finite lattice problem for models of $\PA$. Recently, OpenAI announced a negative solution to the former problem \cite{OAI:A-Negative-Solution-to-the-Finite-Lattice-Representation-Problem-September-24-2026}. Our argument is independent of the results of \cite{OAI:A-Negative-Solution-to-the-Finite-Lattice-Representation-Problem-September-24-2026}.\footnote{The OpenAI proof has two parts, a lattice-theoretic part and a group-theoretic part. For an account of the verification of the lattice-theoretic part, see DeMeo's blog post: \url{https://williamdemeo.org/blog/openai-flrp-claim/}.}

By the Gr\"atzer-Schmidt theorem \cite{gratzer-schmidt}, every algebraic lattice is isomorphic to the congruence lattice of an algebra. Since finite lattices are algebraic, every finite lattice admits a congruence representation, possibly on an infinite algebra. The difficulty in extending Schmerl's argument to this setting is that the canonical partition theorem of Pr\"omel and Voigt requires the underlying set $A$ of the algebra to be finite. Our main observation is that a compactness argument allows us to restrict attention to a suitable finite subset of the algebra at each stage of the construction, thereby dispensing with the finiteness assumption.

We then consider the problem for infinite lattices. Paris \cite[Theorem 3]{paris-not-end} showed that every algebraic distributive lattice with countably many compact elements is isomorphic to $\Lt(\mc{M})$ for some $\mc{M} \models \PA$. Schmerl \cite{schmerl-inf} generalized this to algebraic lattices with at most countably many compact elements that are bounded in the sense of \cite[Section 1.3]{schmerl-inf}. In Section \ref{inf}, we improve these results to show the following:

\begin{introtheorem}\label{inf-lattice-thm}
	Let $L$ be an algebraic lattice with at most countably many compact elements. Every countable nonstandard $\mc{M} \models \PA$ has a cofinal elementary extension $\mc{N}$ such that $\Lt(\mc{N} / \mc{M}) \cong L$.
\end{introtheorem}

Since the interstructure lattice of any two countable models of $\PA$ is algebraic and contains at most countably many compact elements, Theorem \ref{inf-lattice-thm} completely characterizes $\Lt(\mc{M})$ and $\Lt(\mc{N} / \mc{M})$ for countable $\mc{M} \prec \mc{N} \models \PA$. 

The situation for elementary end extensions is quite different. Gaifman \cite{gaifman} and Paris \cite{paris-not-end} independently showed that $\m3$ cannot be represented as the interstructure lattice of an elementary end extension. More generally, two necessary conditions for the realizability of a ranked lattice as a ranked interstructure lattice are known as the Blass and Gaifman conditions \cite[Propositions 4.2.7 and 4.2.12]{ks}. In Section \ref{end-sec}, we exhibit a ten-element lattice admitting an end ranking satisfying both conditions which can only be realized as the interstructure lattice of a cofinal extension.

\subsection*{Declaration of AI Use}

The original proof of Theorem \ref{mainthm}, including the compactness argument, and the counterexample and proof of Theorem \ref{end-ext-neg} were proposed by ChatGPT (OpenAI, GPT-6.3 Astra) in conversation with the author. The author suggested several improvements and raised questions about individual steps of the proof, which led to further refinements by ChatGPT. The proof of Theorem \ref{inf-lattice-thm} was developed through an extended exchange between the author and ChatGPT. The author prepared the present manuscript based on these conversations and used ChatGPT to review preliminary drafts, suggest revisions to the exposition, and generate TikZ code. The author has verified the arguments and assumes full responsibility for the contents of this paper. 

The author received access to ChatGPT Plus via the ChatGPT for Academic Researchers program.

\section{Representations and Canonicity Results}

Given a set $A$, the set $\Eq(A)$ is the set of equivalence relations on $A$. This forms a lattice, with bottom element $\mathbf{0}_A$ being the discrete relation, and top element $\mathbf{1}_A$ the trivial relation.

\subsection{Representations}

\begin{defn}\label{reps}
	Let $L$ be a finite lattice, $A$ a set, and $\alpha : L \to \Eq(A)$.
	
	\begin{enumerate}
		\item $\alpha$ is a \emph{representation} if it is injective and
		\begin{itemize}
			\item $\alpha(0) = \mathbf{1}_A$,
			\item $\alpha(1) = \mathbf{0}_A$, and
			\item $\alpha(x \vee y) = \alpha(x) \wedge \alpha(y)$, for all $x, y \in L$.
		\end{itemize} 
		\item If $\alpha : L \to \Eq(A)$ is a representation and $B \subseteq A$, then $(\alpha | B) : L \to \Eq(B)$ is the function\footnote{Not necessarily a representation, as it may fail to be injective.} defined by $(\alpha | B)(r) = \alpha(r) \cap B^2$ for each $r \in L$. 
		\item If $\alpha: L \to \Eq(A)$ and $\beta : L \to \Eq(B)$ are representations, then $f : A \to B$ is an \emph{embedding} of $\alpha$ into $\beta$ if $f$ is an injection such that for all $x, y \in A$ and $r \in L$, $(x, y) \in \alpha(r)$ iff $(f(x), f(y)) \in \beta(r)$. If $f$ is bijective, then we say $\alpha \cong \beta$ and $f$ \emph{confirms} the isomorphism.
	\end{enumerate}
\end{defn}

We say a representation $\alpha : L \to \Eq(A)$ is finite if $A$ is finite.

\begin{defn}
	Let $A$ be a set and $1 \leq n \in \omega$. Given $\Theta \in \Eq(A)$, define $\Theta^n \in \Eq(A^n)$ by $(\bar{x}, \bar{y}) \in \Theta^n$ if and only if $(x_i, y_i) \in \Theta$ for each $i < n$.
	
	If $\alpha : L \to \Eq(A)$ is a representation, let $\alpha^n : L \to \Eq(A^n)$ be the representation given by $\alpha^n(r) = (\alpha(r))^n$.
\end{defn}

\begin{defn}Let $L$ be a finite lattice and  let $\alpha : L \to \Eq(A)$ and $\beta : L \to \Eq(B)$ be representations.
	\begin{enumerate}
		\item $\Theta \in \Eq(A)$ is \emph{canonical} for $\alpha$ on $B \subseteq A$ if there is $r \in L$ such that $\Theta \cap B^2 = (\alpha | B)(r)$.
		\item\label{arrows} $\alpha \rightarrow \beta$ (``$\alpha$ arrows $\beta$") if whenever $\Theta \in \Eq(A)$, there are $C \subseteq A$ and $r \in L$ such that $\alpha | C \cong \beta$ and $\Theta \cap C^2 = \alpha(r) \cap C^2$.
	\end{enumerate}	
\end{defn}

\subsection{Canonicity}

\begin{defn}
	Let $L$ be a finite lattice, $A$ a set, and $\alpha : L \to \Eq(A)$ a representation. Then $\alpha$ is a 0-CPP (``Canonical Partition Property") representation if for each $r \in L$, $\alpha(r)$ does not have exactly two classes. $\alpha$ is an $(n+1)$-CPP representation if, whenever $\Theta \in \Eq(A)$, there is $B \subseteq A$ such that $\Theta$ is canonical for $\alpha$ on $B$ and $\alpha | B$ is an $n$-CPP representation.
\end{defn}

By \cite[Theorem 4.5.21]{ks} and the discussion preceding it, we have:

\begin{thm}\label{schmerls-thm}
	Let $L$ be a finite lattice. If $L$ has $n$-CPP representations for each standard $n$, then every countable nonstandard $\mc{M} \models \PA$ has a cofinal elementary extension $\mc{N}$ such that $\Lt(\mc{N} / \mc{M}) \cong L$.
\end{thm}

The connection between representations and elementary extensions comes from the existence of definable Skolem functions in models of PA. If $\mc{N} = \mc{M}(a)$, then every intermediate model finitely generated over $\mc{M}$ has the form $\mc{M}(f(a))$ for some $\mc{M}$-definable function $f$. The equivalence relation induced by $f$ determines, on a suitable definable set belonging to the type of $a$, the intermediate model it generates. The canonical partition property allows one to construct a type for which these equivalence relations are precisely those prescribed by the representation. Since every $\mc{K}$ is the union of models $\mc{M}(b)$ for each $b \in K$, it suffices to control the latter.

Consequently, to prove Theorem \ref{mainthm}, it suffices to find, for a given finite lattice $L$, a collection $\mc{C}$ of representations of $L$ containing a 0-CPP representation, and, for each $\beta \in \mc{C}$, a representation $\gamma \in \mc{C}$ such that $\gamma \rightarrow \beta$. This would imply that $\mc{C}$ has $n$-CPP representations for each standard $n \in \omega$.

\subsection{Algebraic lattices and congruence representations}

Given a complete lattice $L$, an element $r \in L$ is \emph{compact} if whenever $r \leq \bigvee X$, there is a finite $F \subseteq X$ such that $r \leq \bigvee F$. $L$ is \emph{algebraic} if it is complete and every element is the join of the compact elements below it.

For a lattice $L$, $L^\bot$ is the order dual of $L$. An algebra $\mc{A} = (A, F)$ consists of a set $A$ and a collection $F$ of functions on powers of $A$. An equivalence relation $\theta$ on $A$ is a congruence of $\mc{A}$ if every operation in $F$ preserves $\theta$. The collection of all congruences on $\mc{A}$, denoted $\Cg(\mc{A})$, is a sublattice of $\Eq(A)$. 

A representation $\alpha : L \to \Eq(A)$ is a \emph{congruence representation} if there is an algebra $\mc{A}$ with universe $A$ such that $\alpha$ is an isomorphism between $L$ and $\Cg(\mc{A})^\bot$. 

\begin{thm}[Gr\"atzer-Schmidt \cite{gratzer-schmidt}]
	Every algebraic lattice is isomorphic to $\Cg(\mc{A})$ for some algebra $\mc{A}$. In particular, every finite lattice admits a congruence representation.
\end{thm}

\section{Proof of Theorem \ref{mainthm}}

\begin{proof}
	By Gr\"{a}tzer-Schmidt \cite{gratzer-schmidt}, for any finite lattice $L$, there is an algebra $\mc{A} = (A, F)$ and an isomorphism $\alpha : L \to \Cg(\mc{A})^\bot$. We can assume that $F$ consists solely of unary functions, contains the identity and is closed under compositions (see \cite[Exercise 4.5.13]{ks}). Let $\mc{C}$ be the collection of representations of the form $\alpha^m | X$, where $1 \leq m \in \omega$ and $X \subseteq A^m$ is finite. 
	
	First, notice that $\mc{C}$ is nonempty. Since $\alpha$ is a representation of a finite lattice $L$, one only needs finitely many elements to witness the injectivity of $\alpha$. Let $X_0$ be a finite collection of such witnesses, and $\alpha | X_0 \in \mc{C}$. Moreover, there is a $0$-CPP representation in $\mc{C}$, since if $\beta \in \mc{C}$, then $\beta^2 \in \mc{C}$ is 0-CPP since each $\beta^2(r)$ has a perfect square number of classes.
	
	\begin{claim}
		For every $\beta \in \mc{C}$, there is $\gamma \in \mc{C}$ such that $\gamma \rightarrow \beta$.
	\end{claim}
	
	Given this claim, one sees that there are $n$-CPP representations of $L$ in $\mc{C}$ for each standard $n$. Theorem \ref{mainthm} follows from Theorem \ref{schmerls-thm}.
	
	We proceed, then, with the proof of the claim. Let $\beta = \alpha^m | X$, with $X$ finite. Let $n = \binom{|X|}{2}$ and enumerate the unordered pairs of distinct elements of $X$ as $\{\bar x_0,\bar y_0\},\ldots, \{\bar x_{n-1},\bar y_{n-1}\}.$ 
	
	First we will show that there is $k$ such that whenever $\Psi \in \Eq(A)$, $\beta$ embeds into $\alpha^k$ and $\Psi^k$ is canonical on the image of this embedding. We fix $k = (n + 1)m$.
	
	Fix $\Psi \in \Eq(A)$. Define $$E = \{ (x, y) \in A^2 : \forall f \in F \: (f(x), f(y)) \in \Psi \}.$$ Notice that $E \in \Cg(\mc{A})$, since $F$ is closed under compositions. In fact, $E$ is the largest congruence of $\mc{A}$ contained in $\Psi$.
	
	Since $E$ is a congruence, there is $r \in L$ such that $\alpha(r) = E$. Then $\beta(r) = \alpha^m(r) \cap X^2 = E^m \cap X^2$. That is, for all $\bar{x}, \bar{y} \in X$, $(\bar{x}, \bar{y}) \in \beta(r)$ if and only if $(x_i, y_i) \in E$ for each $i < m$. This, in turn, is true if and only if for each $i < m$ and $f \in F$, $(f(x_i), f(y_i)) \in \Psi$.
	
	Recall our enumeration $(\bar{x}_0, \bar{y}_0), \ldots (\bar{x}_{n-1}, \bar{y}_{n-1})$ of pairs of distinct elements of $X$. For each $i$, if $(\bar{x}_i, \bar{y}_i) \in \beta(r)$, put $f_i = \mathrm{id}_A$. Otherwise, there is $f_i \in F$ and $j < m$ such that $(f_i((\bar{x}_i)_j), f_i((\bar{y}_i)_j)) \notin \Psi$. Let $F_0 = \{ \mathrm{id} \} \cup \{ f_0, \ldots, f_{n-1} \}$. To make notation concise, given $\bar{x} = (x_0, \ldots, x_{m-1})$ and $f \in F$, let $\overline{f}(\bar{x}) = (f(x_0), \ldots, f(x_{m-1}))$. We define $h : X \to A^k$ by $$(x_0, \ldots, x_{m-1}) \mapsto (\bar{x}, \overline{f_0}(\bar{x}), \ldots, \overline{f_{n-1}}(\bar{x})).$$ Then for all $\bar{x}, \bar{y} \in X$, $s \in L$, we have $(\bar{x}, \bar{y}) \in \beta(s)$ if and only if $(h(\bar{x}), h(\bar{y})) \in \alpha^k(s)$. The forward implication holds because each $f_i$ preserves the congruences of $\mc{A}$ and $\alpha$ is a congruence representation. The reverse implication holds because the first $m$ coordinates of $h(\bar{x})$ are $\bar{x}$. In particular, $(\bar{x}, \bar{y}) \in \beta(r)$ if and only if $(h(\bar{x}), h(\bar{y})) \in \Psi^k$; this is immediate from the choice of the $f_i$'s.
	
	Next, let $B_{\Psi} = \{ f(x_j) : \bar{x} \in X, f \in F_0, j < m \}$. Since $X$ is finite and $F_0$ is finite, $B_{\Psi}$ is finite as well. If $\Theta \in \Eq(A)$ is such that $\Theta \cap B_{\Psi}^2 = \Psi \cap B_{\Psi}^2$, then again by the definition of $h$, $\Theta^k$ is also canonical on the image of $h$.
	
	Consider $\Eq(A)$ as a topological space, with the topology inherited from $2^{A \times A}$. Note that $\Eq(A)$ is closed in $2^{A \times A}$. This can be verified easily as if $R \in 2^{A \times A}$ fails to be an equivalence relation, its failure is witnessed by finitely many ordered pairs. Taking $U$ to be the open set of all relations matching exactly those pairs, we get that $U \cap \Eq(A) = \emptyset$. Since $2^{A \times A}$ is compact and $\Eq(A)$ is closed, we see that $\Eq(A)$ is compact. The set $U_{\Phi, B} = \{ \Theta \in \Eq(A) : \Theta \cap B^2 = \Phi \cap B^2 \}$ is open for any finite $B$ and any $\Phi \in \Eq(A)$, since membership depends only on finitely many coordinates. Above we showed that for each $\Psi \in \Eq(A)$ there is $r \in L$, $B_{\Psi}$ and $h : X \to A^k$ such that $h$ embeds $\beta$ into $\alpha^k$ and for all $\Theta \in U_{\Psi, B_{\Psi}}$, $(\bar{x}, \bar{y}) \in \beta(r)$ if and only if $(h(\bar{x}), h(\bar{y})) \in \Theta^k$. In this case, we say that $\Theta^k$ is canonical on the image of $h$.
	
	Since the $U_{\Psi, B_{\Psi}}$ form an open cover of $\Eq(A)$, by compactness there are \allowbreak $B_0, \ldots, B_{q - 1}$ and embeddings $h_0, \ldots, h_{q-1}$ such that whenever $\Phi \in \Eq(A)$, there is some $i < q$ such that $\Phi^k$ is canonical for the image of $h_i$.
	
	Let $B = \bigcup\limits_{i < q} B_i$. Whenever $\Psi \in \Eq(B)$, it extends to an equivalence relation on $A$ by making the elements of $A \setminus B$ singletons. Therefore, there is $i < q$ such that $\Psi^k$ is canonical on the image of $h_i$. Thus, we have obtained a finite $B \subseteq A$ and $k$ such that for every $\Psi \in \Eq(B)$, there is an embedding of $\beta$ into $(\alpha | B)^k$ on whose image $\Psi^k$ is canonical. Note that $B$ need not be the underlying set of a subalgebra of $\mc{A}$, nor do we require that $\alpha | B$ be a congruence representation.
	
	Let $\iota : \Eq(B)^\bot \to \Eq(B)$ be the identity representation. By the Pr\"{o}mel-Voigt Theorem \cite{promel-voigt}, and more specifically \cite[Corollary 4.5.28]{ks}, there is $t$ such that $\iota^t \rightarrow \iota^k$.
	
	Let $\gamma = (\alpha | B)^t$. Since $h_0$ embeds $\beta$ into $(\alpha | B)^k$, it follows that $\alpha | B$ is injective, and so $\gamma \in \mc{C}$. We claim that $\gamma \rightarrow \beta$. To see this, let $\Theta \in \Eq(B^t)$. There are an embedding $g : B^k \to B^t$ of $\iota^k$ into $\iota^t$ and some $\Psi \in \Eq(B)$ such that $$(g(\bar{x}),g(\bar{y}))\in\Theta \iff (\bar{x},\bar{y}) \in \Psi^k $$ for all $\bar{x}, \bar{y} \in B^k$.
	
	By the preceding argument, there are $i < q$ and $r \in L$ such that $$(h_i(\bar x),h_i(\bar y)) \in \Psi^k \iff (\bar x,\bar y) \in\beta(r).$$
	
	Since $g$ preserves and reflects the coordinatewise powers of every equivalence relation on $B$, $ g\circ h_i$ is an embedding of $\beta$ into $\gamma$. Moreover,
	\[
	\begin{aligned}
	(g(h_i(\bar x)),g(h_i(\bar y)))\in\Theta
	&\iff(h_i(\bar x),h_i(\bar y))\in\Psi^k\\
	&\iff(\bar x,\bar y)\in\beta(r).
	\end{aligned}
	\]
	Thus \(\gamma\longrightarrow\beta\), as required.
	
\end{proof}

Letting $\mc{M}$ be any nonstandard prime model, we immediately have:

\begin{cor}
	For every finite lattice $L$, and any completion $T \neq \TA$ of $\PA$, there is $\mc{N} \models T$ such that $\Lt(\mc{N}) \cong L$.
	\qed
\end{cor}

This proof immediately resolves a number of open questions posed in \cite[Section 10]{aaqkossak}. Question 1 asked if every finite interstructure lattice must be a congruence lattice of a finite algebra. Assuming the negative solution to the Finite Lattice Representation Problem \cite{OAI:A-Negative-Solution-to-the-Finite-Lattice-Representation-Problem-September-24-2026}, this has a negative answer. Question 2 asked if realizability as an interstructure lattice depends on the choice of the countable nonstandard base model; our result answers this negatively. Question 3 asked if the class of finite interstructure lattices is closed under duality; since this class is exactly the class of all finite lattices, we answer this positively. Question 6 asked if the class of finite lattices that can be realized as interstructure lattices is computable; again since this class is the class of all finite lattices, this is answered positively.

Question 4 concerned algebraic lattices in the variety generated by $\m3$. Theorem \ref{inf-lattice-thm}, proved in the next section, answers this affirmatively when $L$ has at most countably many compact elements, even without the restriction on the variety.

\section{Infinite Lattices}\label{inf}

In this section, we prove Theorem \ref{inf-lattice-thm}. As in Schmerl \cite{schmerl-inf} and \cite[Theorem 4.7.3]{ks}, we construct representations of an increasing sequence of finite lattices. Theorem \ref{mainthm} allows us to realize each of these lattices independently. The difficulty lies in ensuring that representations obtained at successive stages are compatible.

To illustrate this difficulty, consider the problem of extending a representation of the two-element chain $\mathbf{2}$ to a representation of $\mathbf{3}$. Suppose $\Lt(\mc{M}(a) / \mc{M}) \cong \mathbf{3}$ and $f$ is $\mc{M}$-definable. To retain canonicity on $\mathbf{2}$, we wish to find a definable set belonging to $\tp(a)$ on which $f$ is either one to one or constant. However, if $\mc{M}(f(a))$ is the intermediate model, this is impossible.

Instead, suppose we construct an extension $\mc{M}(a)$ such that $\Lt(\mc{M}(a) / \mc{M}) \cong \mathbf{H}$, the hexagon lattice $\{ 0, u_0, v_0, u_1, v_1, 1 \}$, ordered so that $0 < u_i < v_i < 1$ for each $i$. Let $\mc{K}_i$ be the intermediate model corresponding to $u_i$, so that $\Lt(\mc{M}(a) / \mc{K}_i) \cong \mathbf{3}$. For any $\mc{M}$-definable $f$, there is $i$ such that $\mc{K}_i(f(a)) = \mc{K}_i$ or $\mc{K}_i(f(a)) = \mc{M}(a)$. That is, by changing the base model, we can make $f$ canonical for a representation of $\mathbf{2}$ while we retain a representation of $\mathbf{3}$. The construction in this proof generalizes this observation.

We review some basics about lattices and substructure lattices; the interested reader can consult \cite[Sections 4.1-4.2]{ks} or \cite[Section 2]{aaqkossak} for a review of these ideas. For a lattice $L$, let $K(L)$ denote the compact elements of $L$. Recall that if $L$ and $L^\prime$ are algebraic lattices, then $K(L) \cong K(L^\prime)$ if and only if $L \cong L^\prime$. For $\mc{M} \prec \mc{N}$, let $\Lato$ denote the collection of compact elements of $\Lt(\mc{N} / \mc{M})$. These correspond directly to substructures of the form $\mc{M}(a)$; that is, the compact elements in $\Lt(\mc{N} / \mc{M})$ are the substructures of $\mc{N}$ that are finitely generated over $\mc{M}$. 

Putting these together, if $L$ is an algebraic lattice and one wishes to realize $L$ as an interstructure lattice $\Lt(\mc{N} / \mc{M})$, it suffices to ensure $\Lato \cong K(L)$.

\subsection{The Extendible Canonical Partition Property}

To motivate the definitions, let $L$ be an algebraic lattice with countably many compact elements. Without loss of generality, we may assume that $1_{L}$ is compact. If not, we pass to an extension $L^\prime$ of $L$ and add a new top element. In $L^\prime$, $1_{L^\prime}$ is compact, and supposing one can realize $L^\prime$ as an interstructure lattice, one easily sees that $L$ is also realizable.

Let $K(L) = \{ k_0, k_1, \ldots \}$ be an enumeration of the compact elements of $L$. Let $L_0 = \{ 0_L, 1_L \}$, and, for each $i$, let $L_{i+1}$ be the join-semilattice generated by $L_i \cup \{ k_i \}$. More precisely, $$L_{n+1} = L_n \cup \{ r \vee k_n : r \in L_n \}.$$ Then each $L_n$ is a finite join-subsemilattice of $K(L)$ containing $0_L, 1_L$ (and is itself a lattice; note that meets in $L_i$ need not agree with meets in $L$). Moreover, $|L_{n+1}| \leq 2|L_n|$ and $$K(L) = \bigcup\limits_{n \in \omega} L_n.$$ This motivates the following definition.

\begin{defn}\label{permitted-ext}
Let $L$ and $E$ be finite lattices. We say that $E$ is a \emph{permitted} extension of $L$ if $L$ is a join-subsemilattice of $E$, $0_L = 0_{E}$, $1_L = 1_{E}$, and $|E| \leq 2|L|$.
\end{defn}

The goal, as mentioned before, is to construct a sequence of representations of the finite lattices $L_n$, ensuring that representations obtained at successive stages of the construction agree on the elements common to both lattices. To this end, we introduce the following strengthening of $n$-CPP:

\begin{defn}[Extendible Canonical Partition Property]\label{ecpp}
Let $L$ be a finite lattice and $\alpha : L \to \Eq(A)$ a representation. Then:
\begin{enumerate}
	\item $\alpha$ is 0-ECPP if $\alpha$ is 0-CPP.
	\item $\alpha$ is $(n+1)$-ECPP if whenever $E$ is a permitted extension of $L$ and $\Theta \in \Eq(A)$, there are $B \subseteq A$ and $\beta : E \to \Eq(B)$ such that $\beta$ is $n$-ECPP, $\beta \restriction L = \alpha | B$, and $\Theta$ is canonical for $\alpha$ on $B$.
\end{enumerate}
\end{defn}

Inductively one can show that if $\alpha$ is $n$-ECPP then $\alpha$ is n-CPP. Moreover, a similar argument to \cite[Lemma 4.5.20]{ks} can be used to show that if $L$ has an $n$-ECPP representation, then $L$ has a finite $n$-ECPP representation. Therefore there is a $\Sigma_1$ $\lpa$ formula $ecpp(L, n)$ expressing this fact. That is, if $L$ has an $n$-ECPP representation, then $\PA$ proves that it does, and therefore it has one in every model of $\PA$.

\begin{prop}\label{reduce-b-to-necpp}
Suppose every finite lattice has an $n$-ECPP representation for each $n \in \omega$. Then Theorem \ref{inf-lattice-thm} holds.
\end{prop}

\begin{proof}
Let $L$ and the lattices $L_i$ be as above and let $\mc{M} \models \PA$ be countable and nonstandard. By overspill, let $c \in M$ be nonstandard such that $\mc{M} \models ecpp(L_0, c)$. Let $\alpha_0 : L_0 \to \Eq(A)$ be a $c$-ECPP representation (in $\mc{M}$) of $L_0$ and let $X_0 = A$. Enumerate the $\mc{M}$-definable equivalence relations $\Theta_0, \Theta_1, \ldots$

Given the $(c-i)$-ECPP representation $\alpha_i : L_i \to \Eq(X_i)$ and $\Theta_i$, find $Y \subseteq X_i$ and $(c-i-1)$-ECPP $\beta : L_{i+1} \to \Eq(Y)$ such that $\beta \restriction L_i = \alpha_i | Y$ and $\Theta_i$ is canonical for $\alpha_i | Y$. Let $X_{i+1} = Y$ and $\alpha_{i+1} = \beta$ and continue.

The sequence $X_0 \supseteq X_1 \supseteq \ldots$ generates a complete type $p(x)$ exactly as in \cite{schmerl-inf} and \cite[Theorem 4.7.3]{ks}. Following those proofs, we have that if $a$ realizes $p(x)$, then $\mc{M} \prec_\text{cof} \mc{M}(a)$ and $\Lt_0(\mc{M}(a) / \mc{M}) \cong K(L)$. We sketch the proof here. First, cofinality is clear since $X_0$ is bounded.

For each $i \in \omega$, let $t_i(x)$ be the $\mc{M}$-definable function sending $x$ to the least element of its $\alpha_{i+1}(k_i)$ class, and let $a_i = t_i(a)$. We claim that $\Lt_0(\mc{M}(a) / \mc{M})$ contains exactly the models $\mc{M}(a_i)$.

Let $d \in \mc{M}(a)$. We show that there is $i$ such that $\mc{M}(d) = \mc{M}(a_i)$. Since there is an $\mc{M}$-definable $f$ such that $\mc{M}(a) \models f(a) = d$, let $\Theta$ be the equivalence relation on $\mc{M}$ induced by $f$. Then there is some $i$ such that $\Theta$ is canonical for $\alpha_i$ on $X_i$. In particular, there is some $k \in K(L)$ such that $\alpha_i(k) \cap X_i^2 = \Theta \cap X_i^2$. Notice that since, for all $j > i$, $\alpha_j \restriction L_i = \alpha_i | X_j$, once $\Theta$ is canonical, it stays canonical. In particular, if $i^\prime$ is such that $k = k_{i^\prime}$, then there are $\mc{M}$-definable functions $g$ and $h$ such that $g(t_{i^\prime}(x)) = f(x)$ and $h(f(x)) = t_{i^\prime}(x)$ for all $x \in X_{j}$ for large enough $j$. Hence $\mc{M}(d) = \mc{M}(a_{i^\prime})$.

Next we show that $\mc{M}(a_i) \preccurlyeq \mc{M}(a_j)$ if and only if $k_i \leq k_j$. If $f$ is such that $\mc{M}(a) \models f(a_j) = a_i$, then there is some $i^\prime$ such that for all $x \in X_{i^\prime}$, $f(t_j(x)) = t_i(x)$. That is, $\alpha_{i^\prime}(k_j)$ refines $\alpha_{i^\prime}(k_i)$. Therefore $k_i \leq k_j$. Conversely, if $k_i \leq k_j$, then for large enough $i^\prime$, $\alpha_{i^\prime}(k_j)$ refines $\alpha_{i^\prime}(k_i)$. Thus, there is an $\mc{M}$-definable $h$ such that $h(t_j(x)) = t_i(x)$ for all $x \in X_{i^\prime}$. Hence $h(a_j) = a_i$.
\end{proof}

\subsection{Anticipating Extensions}

It remains to show that every finite lattice has $n$-ECPP representations for each standard $n$. We will use Theorem \ref{mainthm} to show this. To that end, we associate to each finite lattice $L$ and each $n \in \omega$ a finite lattice $F_n(L)$ containing $L$ as a join-subsemilattice with the same top and bottom elements.

The idea is that $F_n(L)$ anticipates all possible sequences of $n$ successive permitted extensions of $L$. So for each permitted extension $L^\prime$ of $L$, we require that $F_{n+1}(L)$ contains an element $u$ such that $F_n(L^\prime) \cong [u, 1]$ via an isomorphism mapping each $r \in L$ to $r \vee u$. Further, to ensure canonicity, we require that for each $z \in F_{n+1}(L)$ we can find such a $u$ so that $z \vee u = r \vee u$ for some $r \in L$.

We proceed with the construction. Let $F_0(L) = L$. Suppose that $F_n(L)$ has been defined for every finite $L$. Fix a finite lattice $L$ and let $E_0, \ldots, E_{k-1}$ enumerate, up to isomorphism over $L$, the permitted extensions of $L$ with each copy occurring twice. For each $i < k$, let $G_i$ be a copy of $F_n(E_i)$. We let $F_{n+1}(L)$ be $L \cup \bigcup\limits_{i < k} G_i$, identifying the top element of each of these. We keep the ordering on $L$ and on each $G_i$ individually, and for $r \in L$, $s \in G_i$, letting $r^{(i)}$ be the copy of $r$ in $G_i$, we put $r \leq s$ iff $r^{(i)} \leq s$.

Joins in $L$ and in each $G_i$ are preserved. Moreover, for $r \in L$ and $s \in G_i$, we have $r \vee s = r^{(i)} \vee_{G_i} s$, and if $s \in G_i, t \in G_j$, for $i \neq j$, then $s \vee t = 1$. Lastly, note that for all $i$ and $s \in G_i$, $0_L \leq s$. Hence $F_{n+1}(L)$ is a finite join-semilattice with least element $0_L$, and therefore is a lattice.

For each $i < k$, let $u_i$ be the least element of $G_i$. Then $[u_i, 1] \cong G_i \cong F_n(E_i)$. For each $r \in L$, $r \vee u_i = r^{(i)}$.

We will need the following observation: 

\begin{rem}\label{key-obs}
Given $s \in F_{n+1}(L)$ and any permitted extension $E$ of $L$, there are $r \in L$ and $i$ such that $E_i \cong E$ over $L$ and $s \vee u_i = r \vee u_i$.
\end{rem}

Indeed, if $s \in L$, take $r = s$. Otherwise, there is some $j$ such that $s \in G_j$. Since there are two $i$ such that $E_i \cong E$, choose $i$ such that $i \neq j$. Then $s \vee u_i = 1$, so we can take $r = 1$.

\begin{figure}[ht]
	\centering
	\begin{tikzpicture}[
	x=.077\linewidth,
	y=8mm,
	vertex/.style={
		circle,
		fill=black,
		inner sep=1.8pt,
		outer sep=0pt
	},
	every label/.style={
		font=\small,
		inner sep=2pt
	},
	line width=0.5pt
	]
	
	% The original lattice L
	\node[vertex,label=below:$0$] (bot) at (0,0) {};
	\node[vertex,label=above:$1$] (top) at (0,7) {};
	
	% Least elements of the eight copies
	\node[vertex,label=left:$u_0$]  (u0) at (-5.3,3.5) {};
	\node[vertex,label=right:$u_1$] (u1) at (-3.7,3.0) {};
	\node[vertex,label=right:$u_2$] (u2) at (-2.4,2.4) {};
	\node[vertex,label=right:$u_3$] (u3) at (-1.0,1.8) {};
	
	\node[vertex,label=left:$u_4$]  (u4) at (1.0,1.8) {};
	\node[vertex,label=left:$u_5$]  (u5) at (2.4,2.4) {};
	\node[vertex,label=left:$u_6$]  (u6) at (3.7,3.0) {};
	\node[vertex,label=right:$u_7$] (u7) at (5.3,3.5) {};
	
	% Edges from 0
	\foreach \i in {0,...,7}
	\draw (bot) -- (u\i);
	
	% Two-element chains
	\foreach \i in {0,7}
	\draw (u\i) -- (top);
	
	% Three-element chains
	\foreach \i in {1,6}
	\draw (u\i)
	-- ++(0,1) node[vertex] {}
	-- (top);
	
	% Four-element chains
	\foreach \i in {2,5}
	\draw (u\i)
	-- ++(0,1.1) node[vertex] {}
	-- ++(0,1.1) node[vertex] {}
	-- (top);
	
	% Four-element Boolean lattices
	\foreach \i in {3,4} {
		\draw (u\i)
		-- ++(-0.55,2.2) node[vertex] {}
		-- (top);
		\draw (u\i)
		-- ++(0.55,2.2) node[vertex] {}
		-- (top);
	}
	
	\end{tikzpicture}
	\caption{The lattice $F_1(\mathbf{2})$. The intervals
		$[u_i,1]$ and $[u_{7-i},1]$ are isomorphic for each
		$i<4$, corresponding to the two copies of each
		permitted extension of $\mathbf{2}$.}
	\label{fig:F1(2)}
\end{figure}
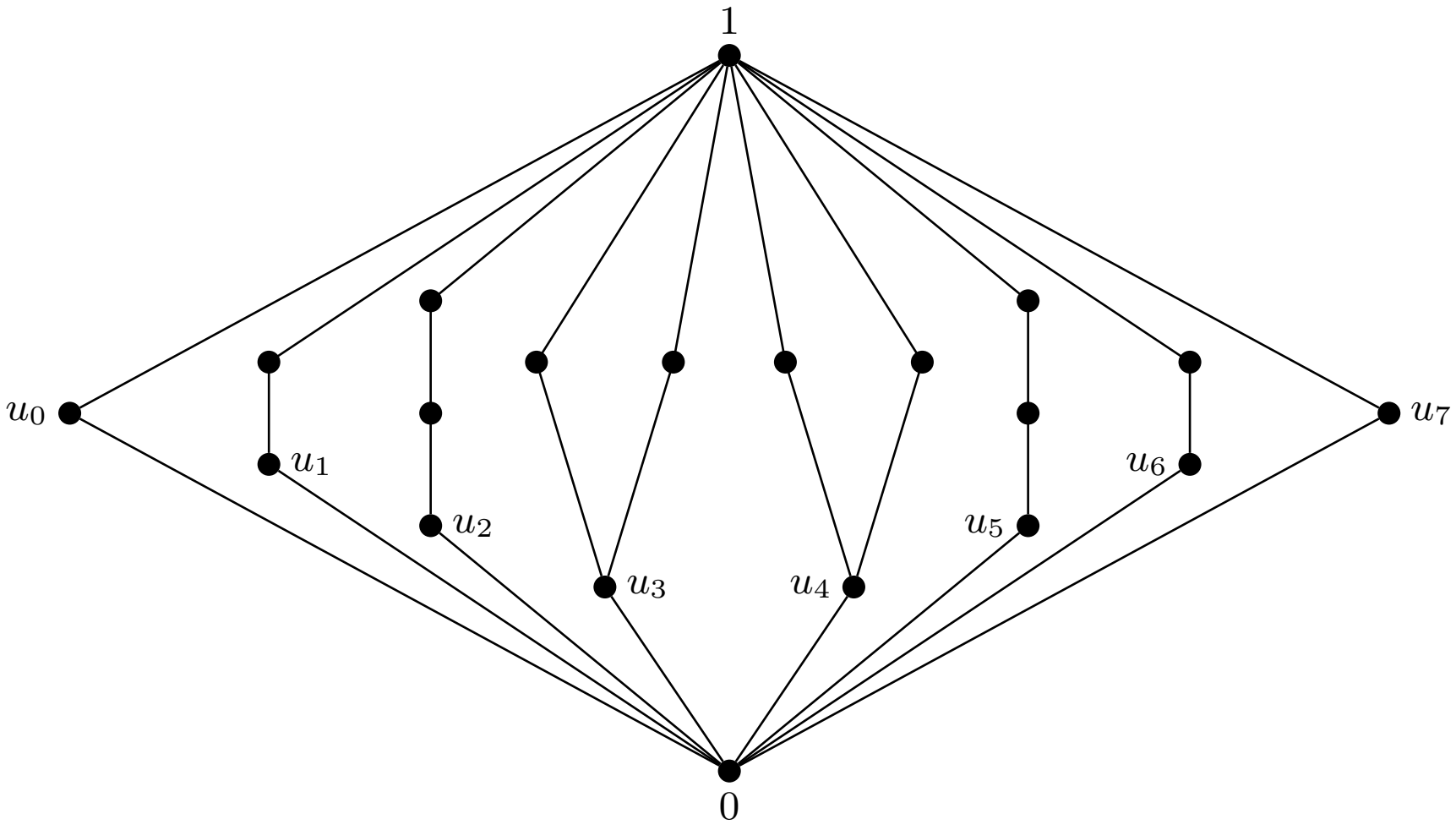

For example, the permitted extensions of $\mathbf{2}$, up to isomorphism, are the chains $\mathbf{2}, \mathbf{3}, \mathbf{4}$, and the Boolean algebra $\b2$. Figure \ref{fig:F1(2)} shows the resulting lattice $F_1(\mathbf{2})$.

\subsection{Proof of Theorem \ref{inf-lattice-thm}}

By Proposition \ref{reduce-b-to-necpp} it suffices to prove the following:

\begin{thm}
Every finite lattice has an $n$-ECPP representation for each $n \in \omega$.
\end{thm}

\begin{proof}
By Theorem \ref{mainthm}, for every finite lattice $L$, every countable nonstandard $\mc{M}$ has a cofinal elementary extension $\mc{N}$ such that $\Lt(\mc{N} / \mc{M}) \cong F_n(L)$. We prove the following claim, which implies the theorem:

\begin{claim}
	For every $n \in \omega$ and every finite lattice $L$, suppose $\mc{M} \prec_\text{cof} \mc{N} = \mc{M}(a)$ is such that $\Lt(\mc{M}(a) / \mc{M}) \cong F_n(L)$ via the isomorphism $s \mapsto \mc{M}_s$. For each $r \in L$, let $t_r$ be an $\mc{M}$-definable function such that $\mc{M}(t_r(a)) = \mc{M}_r$. If $X \in \Def(\mc{M})$ is bounded such that $a \in X^{\mc{N}}$, there is an $\mc{M}$-definable $Y \subseteq X$ such that $a \in Y^{\mc{N}}$ and, in $\mc{M}$, the functions $t_r$ induce an $n$-ECPP representation of $L$ on $Y$.
\end{claim}

We prove this claim by induction on $n$, simultaneously for all finite lattices $L$. First, if $n = 0$, then $F_0(L) = L$. The argument in the proof of \cite[Theorem 1.4(1)]{schmerl_n5} shows that there is an $\mc{M}$-definable $B$ such that $a \in B^{\mc{N}}$ and the $t_r$'s induce a 0-CPP representation of $L$ on every $\mc{M}$-definable $A \subseteq B$ with $a \in A^{\mc{N}}$. Take $Y = B \cap X$.

Now suppose the claim holds for $n$, every finite lattice $E$, and every $\mc{K} \prec_\text{cof} \mc{N} = \mc{K}(a)$ such that $\Lt(\mc{N} / \mc{K}) \cong F_n(E)$. Let $L$ be a finite lattice and suppose $\mc{M} \prec_\text{cof} \mc{N} = \mc{M}(a)$ is such that $\Lt(\mc{M}(a) / \mc{M}) \cong F_{n+1}(L)$. Since $L$ is a join-subsemilattice of $F_{n+1}(L)$ containing $0$ and $1$, the argument for $n = 0$ yields an $\mc{M}$-definable $A \subseteq X$ such that $a \in A^{\mc{N}}$ and the $t_r$'s induce a 0-CPP representation $\alpha : L \to \Eq(A)$. We show that, in $\mc{M}$, $\alpha$ is $(n+1)$-ECPP.

Let $\Theta \in \Eq(A)$ be $\mc{M}$-definable and $E$ a permitted extension of $L$. We aim to find $Y \subseteq A$ and an $n$-ECPP representation $\beta : E \to \Eq(Y)$ such that $\beta \restriction L = \alpha | Y$ and $\Theta$ is canonical for $\alpha$ on $Y$.

Let $f$ be the $\mc{M}$-definable function sending $x \in A$ to the least element of its $\Theta$-class. Then there is $s \in F_{n+1}(L)$ such that $\mc{M}(f(a)) = \mc{M}_s$. By Remark \ref{key-obs}, there are $i$ and $r \in L$ such that $E_i \cong E$ and $s \vee u_i = r \vee u_i$. Let $\mc{K} = \mc{M}_{u_i}$. Then $\Lt(\mc{M}(a) / \mc{K}) \cong [u_i, 1] \cong F_n(E)$. Let $s \mapsto \mc{K}_s$ denote the isomorphism from $F_n(E)$ to $\Lt(\mc{M}(a) / \mc{K})$. Moreover, $$\mc{K}(f(a)) = \mc{M}_{s \vee u_i} = \mc{M}_{r \vee u_i} = \mc{K}(t_r(a)).$$ Therefore, there is a $\mc{K}$-definable $Y \subseteq A^{\mc{K}}$ with $a \in Y^{\mc{N}}$ such that $f(y) = f(z)$ if and only if $t_r(y) = t_r(z)$ for all $y, z \in Y$. That is, $\Theta$ is canonical on $Y$.

Moreover, for each $r \in L$, $\mc{K}(t_r(a)) = \mc{M}_{u_i \vee r} = \mc{K}_r$. Therefore, the $t_r$ still generate the intermediate models for $r \in L$.

We have $\mc{K} \prec_\text{cof} \mc{N} = \mc{K}(a)$ and $\Lt(\mc{N} / \mc{K}) \cong F_n(E)$. For each $s \in E \setminus L$, we choose $\mc{K}$-definable $t_s$ so that $\mc{K}(t_s(a)) = \mc{K}_s$. By induction, there is a $\mc{K}$-definable $Z \subseteq Y$ such that the representation $\beta : E \to \Eq(Z)$ with $\beta(s)$ given by the equivalence relation induced by $t_s$ (for $r \in L$, these are precisely the same $t_r$ as before) is $n$-ECPP. Notice that since $Z \subseteq Y$, $\Theta \cap Z^2 = \alpha(r) \cap Z^2 = \beta(r) \cap Z^2$.

Since $A$ is a bounded definable set, the assertion that there exists $Z \subseteq A$ and an $n$-ECPP representation $\beta : E \to \Eq(Z)$ such that $\beta \restriction L = \alpha | Z$ and $\Theta \cap Z^2 = \alpha(r) \cap Z^2$ is arithmetical with parameters in $\mc{M}$. By elementarity, it is true in $\mc{M}$. Hence $\alpha$ is $(n+1)$-ECPP.

Since $\mc{M}$ can be taken to be an arbitrary countable nonstandard model of $\PA$, it follows that $$\PA \vdash ecpp(L, n)$$ for each $n \in \omega$. Thus $L$ has an $n$-ECPP representation for each $n \in \omega$.
\end{proof}

Immediately, we obtain the following characterization of lattices which can be represented as $\Lt(\mc{M})$ for countable $\mc{M} \models \PA$.

\begin{cor}
For a lattice $L$, the following are equivalent:
\begin{enumerate}
	\item\label{lt-ctbl-pa} There is a countable $\mc{M} \models \PA$ such that $\Lt(\mc{M}) \cong L$.
	\item\label{subalg-lt} $L$ is isomorphic to the subalgebra lattice of a countable algebra.
	\item\label{alg-ctbly-compact} $L$ is algebraic and has at most countably many compact elements.
\end{enumerate}

\begin{proof}
$\eqref{subalg-lt} \iff \eqref{alg-ctbly-compact}$ is the countable case of the well-known characterization of Birkhoff and Frink \cite{birkhoff-frink}. Theorem \ref{inf-lattice-thm} shows $\eqref{alg-ctbly-compact} \implies \eqref{lt-ctbl-pa}$. For $\eqref{lt-ctbl-pa} \implies \eqref{subalg-lt}$, given a countable model $\mc{M} \models \PA$, expand it by its definable Skolem functions. The resulting countable algebra has, as its subalgebras, the elementary submodels of $\mc{M}$.
\end{proof}
\end{cor}

\section{Elementary End Extensions}\label{end-sec}

Theorem \ref{mainthm} still leaves open \cite[Chapter 12, Question 4]{ks}: which finite lattices $L$ does every (countable) $\mc{M}$ have an elementary end extension $\mc{N}$ such that $\Lt(\mc{N} / \mc{M}) \cong L$. Recall that if $\mc{M} \subseteq \mc{N}$, we say $\mc{N}$ is an \emph{end extension} of $\mc{M}$, denoted $\mc{M} \subseteq_\text{end} \mc{N}$, if whenever $a \in M$ and $b \in N \setminus M$, then $a < b$. We say $\mc{N}$ is a \emph{mixed} extension of $\mc{M}$ if it is neither a cofinal extension nor an end extension.

\begin{thm*}[Gaifman's Splitting Theorem]
	If $\mc{M} \preccurlyeq \mc{N}$, there is a unique $\mc{K}$ such that $\mc{M} \preccurlyeq_\text{cof} \mc{K} \preccurlyeq_\text{end} \mc{N}$.
\end{thm*}

As a result of Gaifman's Splitting Theorem, we define, for each $\mc{K} \in \Lt(\mc{N} / \mc{M})$, the rank of $\mc{K}$, $r(\mc{K})$, as the unique $\overline{\mc{K}}$ such that $\mc{K} \preccurlyeq_\text{cof} \overline{\mc{K}} \preccurlyeq_\text{end} \mc{N}$. $r$ is called a rank function, and the set $\{ r(\mc{K}) : \mc{K} \in \Lt(\mc{N} / \mc{M}) \}$ is the \emph{rankset} of $\Lt(\mc{N} / \mc{M})$.

One notes that if $\mc{K}_0 \prec \mc{K}_1 \in \Lt(\mc{N} / \mc{M})$, then $\mc{K}_0 \prec_\text{end} \mc{K}_1$ if and only if $\mc{K}_0 = r(\mc{K}_0) \cap \mc{K}_1$. In particular, $\mc{M} \prec_\text{end} \mc{N}$ if $r(\mc{M}) = \mc{M}$. 

Similarly, $\mc{K}_0 \prec_\text{cof} \mc{K}_1$ if and only if $r(\mc{K}_0) = r(\mc{K}_1)$, and in particular, $\mc{M} \prec_\text{cof} \mc{N}$ if $r(\mc{M}) = \mc{N}$.

Schmerl \cite{schmerl-cpp} introduced ranked lattices; the definition was revised in \cite[Definition 4.2.6]{ks}. We repeat this revised definition here. If $L$ is a lattice and $r : L \to L$ is a function, then $(L, r)$ is a ranked lattice if for each $x, y \in L$:
\begin{enumerate}
	\item $x \leq r(x)$,
	\item $r(r(x)) = r(x)$,
	\item $r(x) \leq r(y)$ or $r(y) \leq r(x)$,
	\item $r(x \vee y) = r(x) \vee r(y)$.
\end{enumerate}
For a finite lattice $L$, every linearly ordered subset $R$ containing $1$ is the rankset of a unique ranking, given by $r(x) = \operatorname{min} \{ y \in R : x \leq y \}$.

$\Lt(\mc{N} / \mc{M})$, together with the rank function $r(\mc{K}) = \overline{\mc{K}}$ above, forms a ranked lattice, denoted $\Ltr(\mc{N} / \mc{M})$.

Every finite lattice has an expansion to a ranked lattice. One obvious way is to make $r(x) = 1$ for each $x \in L$. We call such a ranking a \emph{cofinal ranking}, since if $\Ltr(\mc{N} / \mc{M}) \cong (L, r)$ with $r(x) = 1$ for all $x \in L$, then $\mc{M} \prec_\text{cof} \mc{N}$. Theorem \ref{mainthm} shows that whenever $L$ is a finite lattice and $r$ is the cofinal ranking on $L$, then every countable nonstandard $\mc{M}$ has an elementary extension $\mc{N}$ such that $\Ltr(\mc{N} / \mc{M}) \cong (L, r)$.

If $(L, r)$ is a ranked lattice such that $r(0) = 0$, we say $r$ is an \emph{end} rank function. We refer to $(L, r)$ as an \emph{end-ranked} lattice in this case.

Propositions 4.2.7 and 4.2.12 of \cite{ks} provide the following necessary conditions for when a finite, ranked lattice can be realized as an interstructure lattice:
\begin{enumerate}
	\item (Blass condition) If $r(x) = r(y)$, then $r(x) = r(x \wedge y)$ for all $x, y \in L$.
	\item (Gaifman condition) If $x < y < x \vee z$, $r(z) = z$, and $x \wedge z = y \wedge z$, then $x = y$.
\end{enumerate}

\begin{figure}[htbp]
	\centering
	\begin{tikzpicture}[x=.5cm, y=.5cm]
	\tikzstyle{every node}=[draw, circle]
	\node[fill=black, label=right:{$1$}] (one) at (-4, 2) {};
	\node[fill=black, label=right:{$b$}] (b) at (-2, 0) {};
	\node[label=right:{$a$}] (a) at (-2, -2) {};
	\node[label=left:{$c$}] (c) at (-6, 0) {};
	\node[label=right:{$0$}] (zero) at (-4, -4) {};
	\draw (zero) -- (a) -- (b) -- (one) -- (c) -- (zero);
	
	\node[fill=black] (o) at (4, 2) {};
	\node[fill=black] (bb) at (6, 0) {};
	\node (aa) at (6, -2) {};
	\node (cc) at (2, 0) {};
	\node[fill=black] (z) at (4, -4) {};
	\draw (z) -- (aa) -- (bb) -- (o) -- (cc) -- (z);
	\end{tikzpicture}
	\caption{Two rankings of $\n5$. The filled vertices form the rankset. The ranking on the left is not realizable, while the ranking on the right is.}
	\label{n5-diagram}
\end{figure}
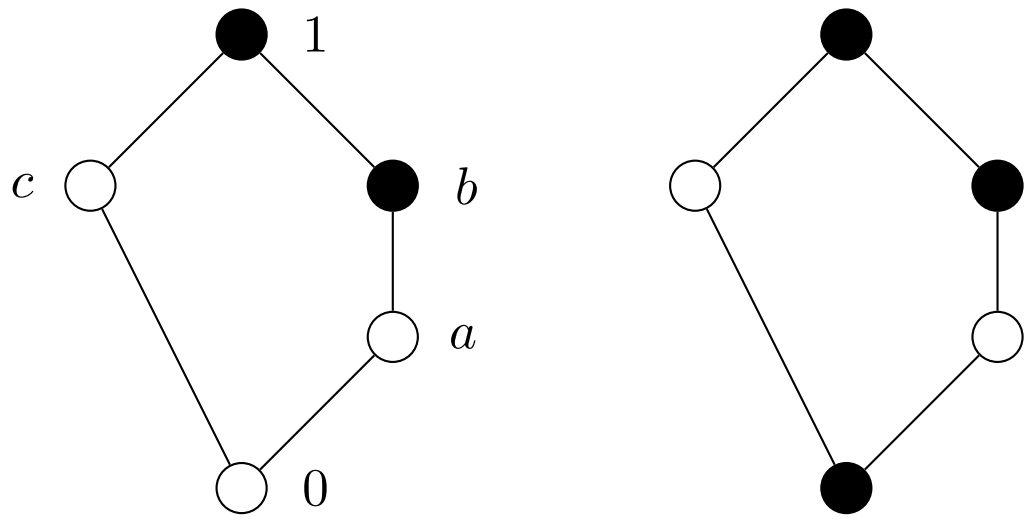

Not every finite ranked lattice satisfying these two conditions can be realized as a ranked interstructure lattice. Figure \ref{n5-diagram} shows two rankings of $\n5$ that satisfy the Blass and Gaifman conditions. \cite[Theorem 4.6.1]{ks} shows that the ranking with rankset $\{b, 1\}$ cannot be realized.

However, every countable model $\mc{M}$ has an elementary end extension $\mc{N}$ such that $\Lt(\mc{N} / \mc{M}) \cong \n5$. One naturally asks whether, then, every finite lattice admitting an end ranking satisfying the Blass and Gaifman conditions must be realizable as the interstructure lattice of an elementary end extension. Our next result answers this negatively.

\begin{thm}\label{end-ext-neg}
	There is a finite lattice $L$ admitting an end-ranking satisfying the Blass and Gaifman conditions such that whenever $\mc{M} \prec \mc{N}$ and $\Lt(\mc{N} / \mc{M}) \cong L$, then $\mc{M} \prec_\text{cof} \mc{N}$. That is, $L$ has an end ranking, but no $\mc{M}$ has an elementary end extension $\mc{N}$ realizing $L$ as an interstructure lattice.
\end{thm}

\begin{proof}
	Let $L = \{0, u, x, a, b, p, q, w, c, 1 \}$, ordered so that:
	\begin{align*}
	0&<u<x<a<b<1,\\
	u&<p<q<b,\\
	0&<w<c<1,\\
	x&<c.
	\end{align*}
	
	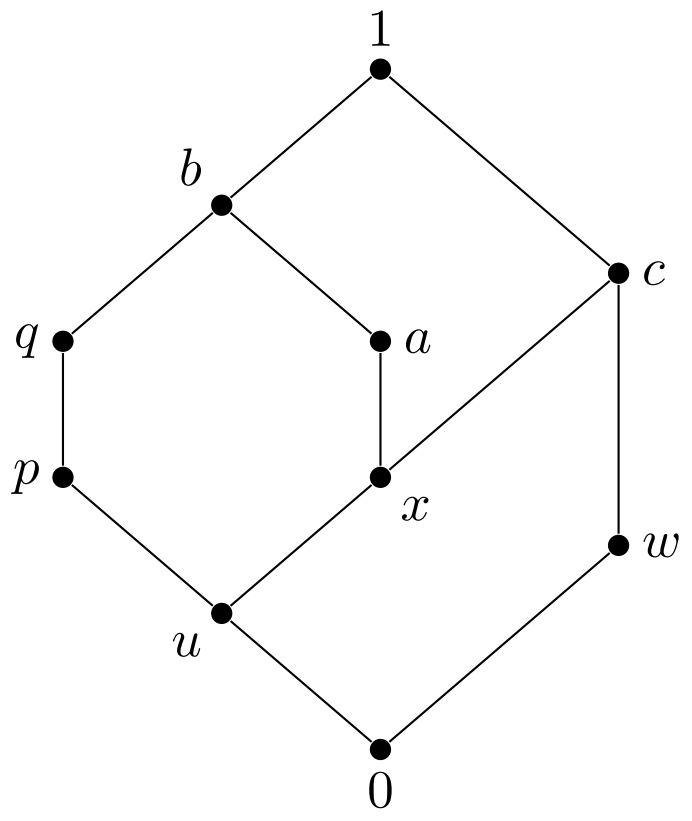
\begin{figure}[htbp]
		\centering
		\begin{tikzpicture}[
		x=1.05cm, y=0.9cm,
		vertex/.style={circle, fill=black, inner sep=0pt, minimum size=4pt},
		every label/.style={inner sep=2pt}
		]
		\node[vertex,label=below:$0$]        (0) at (1,0) {};
		\node[vertex,label=below left:$u$]   (u) at (0,1) {};
		\node[vertex,label=left:$p$]         (p) at (-1,2) {};
		\node[vertex,label=left:$q$]         (q) at (-1,3) {};
		\node[vertex,label=above left:$b$]   (b) at (0,4) {};
		\node[vertex,label=below right:$x$]  (x) at (1,2) {};
		\node[vertex,label=right:$a$]        (a) at (1,3) {};
		\node[vertex,label=right:$w$]        (w) at (2.5,1.5) {};
		\node[vertex,label=right:$c$]        (c) at (2.5,3.5) {};
		\node[vertex,label=above:$1$]        (1) at (1,5) {};
		
		\draw (0) -- (u) -- (p) -- (q) -- (b) -- (1)
		(u) -- (x) -- (a) -- (b)
		(0) -- (w) -- (c) -- (1)
		(x) -- (c);
		\end{tikzpicture}
		\caption{The ten-element lattice $L$.}
		\label{fig:ten-element-lattice}
	\end{figure}
	Figure \ref{fig:ten-element-lattice} shows a Hasse diagram of this counterexample. Notice that $[u, b]$ is isomorphic to the hexagon lattice $\mathbf{H}$ and the intervals $[0, c]$ and $[x, 1]$ are isomorphic to $\n5$.
	
	Let $r$ be the ranking with rankset $R = \{ 0, b, 1 \}$. We show the Blass condition: 
	
	\begin{itemize}
		\item If $r(s) = r(t) = 0$, then $s = t = s \wedge t = 0$.
		\item If $r(s) = r(t) = b$, then $s, t \in [u, b]$. In this case, $u \leq s \wedge t \leq b$, and hence $r(s \wedge t) = b$.
		\item If $r(s) = r(t) = 1$, then $s, t \in [w, 1]$. Again, $w \leq s \wedge t \leq 1$, and so $r(s \wedge t) = 1$.
	\end{itemize}
	
	To show the Gaifman condition, suppose $s < t < s \vee z$, $r(z) = z$, and $s \wedge z = t \wedge z$. Then $z = 0$, $z = b$, or $z = 1$. $z = 0$ would mean $s < t < s$, which is impossible. Suppose $z = 1$. Then $s \wedge 1 = s$ and $t \wedge 1 = t$ so $s = t$.
	
	Lastly, suppose $z = b$. Assume $s \leq b$. Then $t \leq b$ as well, and $s \wedge b = t \wedge b$ implies $s = t$. If not, then $s, t \in \{ w, c \}$. If $s = w$ and $t = c$, then $s \wedge b = 0 \neq t \wedge b = x$.
	
	Now suppose $\mc{M} \prec \mc{N}$ and $\Ltr(\mc{N} / \mc{M}) \cong (L, \rho)$. In particular, let $r \mapsto \mc{M}_r$ be the isomorphism mapping $L$ to $\Lt(\mc{N} / \mc{M})$, so that, for example, $\Lt(\mc{M}_b / \mc{M}_u) \cong \mathbf{H}$.
	
	We show that $\rho(0) = 1$; that is, that $\mc{M} \prec_\text{cof} \mc{N}$. Suppose it isn't, so $\rho(0) < 1$.
	
	By the Gaifman condition, since $u < x < u \vee w = c$, and $u \wedge w = x \wedge w = 0$, it cannot be the case that $\rho(w) = w$. Similarly, since $a < b < a \vee c = 1$, and $a \wedge c = b \wedge c = x$, $\rho(c) \neq c$. This means that $\rho(w) \neq c$ also, since $\rho(\rho(w)) = \rho(w)$. Therefore, since $w \leq \rho(w)$, and $c \leq \rho(c)$, we have that $\rho(w) = \rho(c) = 1$.
	
	Next, $\rho(b) = b$. If not, then $\rho(b) = 1$, and by the Blass condition, $\rho(b) = \rho(w) = 1$ implies $\rho(b \wedge w) = 1$. But $b \wedge w = 0$, which contradicts our assumption that $\rho(0) \neq 1$.
	
	Since $[u, b] \cong \mathbf{H}$, it follows from \cite[Corollary 4.2.14]{ks} that $\mc{M}_u \prec_\text{cof} \mc{M}_b$. Therefore $\rho(x) = \rho(b) = b$.
	
	In particular, $\mc{M}_x \prec_\text{cof} \mc{M}_b \prec_\text{end} \mc{N}$. This means that $\mc{N}$ is a mixed extension of $\mc{M}_x$. Since $[x, 1] \cong \n5$, this would provide an example of a mixed $\n5$-extension, which Schmerl rules out in \cite[Theorem 3]{schmerl_n5}.
\end{proof}

\section{Further Questions}

Several natural questions concerning the lattice problem remain open.

\begin{ques}
	Is it the case that for every finite lattice $L$ and every uncountable $\mc{M} \models \PA$, there is $\mc{M} \prec \mc{N}$ such that $\Lt(\mc{N} / \mc{M}) \cong L$?
\end{ques}

If we insist that $\mc{N}$ is a cofinal extension of $\mc{M}$, the above question is open even for the lattice $L = 2$. It appears as Question 2 in \cite[Chapter 12]{ks}. 

Our work in Theorem \ref{end-ext-neg} shows that we do not yet have a complete characterization of the obstructions for a lattice to be realized as an end extension. This is Question 4 in \cite[Chapter 12]{ks}, which we repeat here:

\begin{ques}
	Which finite lattices $L$ are such that every $\mc{M}$ has an elementary end extension $\mc{N}$ such that $\Lt(\mc{N} / \mc{M}) \cong L$? What about if we insist $\mc{M}$ is countable?
\end{ques}

Theorem \ref{mainthm} establishes that, among countable nonstandard models, realizability of finite lattices as interstructure lattices of cofinal extensions is independent of the base model. We ask the analogous question for elementary end extensions:

\begin{ques}
	Let $L$ be a finite lattice. Are the following equivalent?
	\begin{enumerate}
		\item Some $\mc{M} \models \PA$ has an elementary end extension $\mc{N}$ such that $\Lt(\mc{N} / \mc{M}) \cong L$.
		\item There is a model $\mc{M} \models \TA$ such that $\Lt(\mc{M}) \cong L$.
		\item Every countable $\mc{M} \models \PA$ has an elementary end extension $\mc{N}$ such that $\Lt(\mc{N} / \mc{M}) \cong L$.
	\end{enumerate}
\end{ques}

\bibliographystyle{plain}
\bibliography{refs}

\end{document}